\documentclass[a4paper,11pt,leqno]{article}
\usepackage{amssymb, amsmath, amsthm, graphicx, color, epsfig, amsfonts, tikz, url}
\usepackage{xtab,booktabs}
\usepackage{enumitem}
\usepackage[normalem]{ulem}

\usepackage{thmtools} 
\newtheorem{thm}{Theorem}[section]
\newtheorem{lem}[thm]{Lemma}

\newtheorem{prop}[thm]{Proposition}

\declaretheoremstyle[bodyfont=\normalfont,qed=$\square$]{remark}
\declaretheorem[style=remark,numberlike=thm,name=Remark]{rem}
\numberwithin{equation}{section}

\def\R{{\mathbb{R}}}

\def\Z{{\mathbb{Z}}}
\def\T{{\mathbb{T}}}

\def\E{{\mathbb E}}
\def\e{\varepsilon}
\renewcommand{\P}{{\mathbb P}}

\allowdisplaybreaks

\newcommand{\bzero}{\mathbf 0}
\newcommand{\bone}{\mathbf 1}

\newcommand{\bc}{\mathbf c}

\newcommand{\bF}{\mathbf F}

\newcommand{\bi}{\mathbf i}
\newcommand{\bI}{\mathbf I}

\newcommand{\bJ}{\mathbf J}

\newcommand{\blam}{{\boldsymbol \lambda}}
\newcommand{\bLam}{{\boldsymbol \Lambda}}

\newcommand{\bq}{\mathbf q}
\newcommand{\bQ}{\mathbf Q}
\newcommand{\bR}{\mathbf R}

\newcommand{\bv}{\mathbf v}
\newcommand{\bw}{\mathbf w}

\newcommand{\cC}{\mathcal C}

\newcommand{\cO}{\mathcal O}

\newcommand{\cR}{\mathcal R}

\newcommand{\cU}{\mathcal U}
\newcommand{\cV}{\mathcal V}

\newcommand{\diag}{\operatorname{diag}}

\renewcommand{\div}{\operatorname{div}}
\renewcommand{\tilde}{\widetilde}

\definecolor{darkgreen}{rgb}{0,0.7,0}
\definecolor{orange}{rgb}{1,0.45,0}

\title{Derivation of the incompressible Navier--Stokes equations from a weakly asymmetric lattice gas}
\author{Patrick van Meurs$^{1)}$ \and Kenkichi Tsunoda$^{2)}$ \and Lu Xu$^{3)}$}
\date{}

\begin{document}
\maketitle

\begin{abstract}
We derive the incompressible Navier--Stokes equations, with the standard nonlinearity and viscosity one, from a weakly asymmetric stochastic lattice gas in every dimension $d \geq 2$. The model uses only the $2d$ unit lattice velocities and local transitions given by species exclusion, collisions, and weakly asymmetric site exchanges, which swap all particles between neighboring sites. Previous derivations were restricted to $d=3$ with a specific set of 24 velocities, relied on the nongradient method, or were conditional on an unproven spectral gap estimate. Our proof is unconditional and avoids the nongradient method.

\footnote{
\hskip -6mm
$^{1)}$ Faculty of Mathematics and Physics, Institute of Science and Engineering, Kanazawa University, Kakuma, Kanazawa 920-1192, Japan. e-mail: \texttt{pjpvmeurs@staff.kanazawa-u.ac.jp}.
\par\noindent
$^{2)}$ Faculty of Mathematics, Kyushu University, 744 Motooka, Nishi-ku, Fukuoka 819-0395, Japan. e-mail: \texttt{tsunoda@math.kyushu-u.ac.jp}.
\par\noindent
$^{3)}$ Gran Sasso Science Institute, Viale Luigi Rendina 28, 67100 L'Aquila, Italy. e-mail: \texttt{lu.xu@gssi.it}.}

\footnote{
\hskip -6mm
Abbreviated title $($running head$)$: Incompressible Navier--Stokes from a lattice gas.}
\end{abstract}

\tableofcontents

\section{Introduction}
\label{s:intro}

Deriving macroscopic equations such as the Navier--Stokes equations rigorously from microscopic dynamics is a fundamental problem in statistical physics. In the context of stochastic lattice gases, the incompressible Navier--Stokes equations were first derived by Esposito, Marra and Yau \cite{EMY}, and Quastel and Yau \cite{QY} subsequently obtained global weak solutions and large deviations. These are landmark results, but they come with substantial restrictions: 
\begin{enumerate}
  \item They hold only in dimension $d \geq 3$ \cite{EMY} and $d=3$ \cite{QY}, respectively. In their scaling, in which the macroscopic velocity is of the order of the lattice spacing, this restriction is intrinsic: for $d \leq 2$ the equilibrium fluctuations dominate the velocity field, and no deterministic limit can be expected \cite[Section 1]{QY}.
  \item The standard Navier--Stokes nonlinearity is obtained only for a particular velocity set in dimension three, called Model II. It consists of the 24 vectors obtained from $(1,1,w)$ by reflections and permutations of the coordinates, where $w$ is the positive root of $w^4-6w^2-1=0$; this choice makes the fourth moments of the velocity set isotropic. For the simplest velocity set $\cV=\{\pm e_i;\ i=1,\ldots,d\}$, called Model I, the limiting equation contains an additional anisotropic term \cite[Section 2]{EMY}.
  \item The proofs rely on the nongradient method combined with a multiscale analysis, and the viscosity is characterized only through a variational formula of Green--Kubo type. In particular, it is not known whether the viscosity of Model II is isotropic \cite{EMY,QY}.
\end{enumerate}

Beltr\'an and Landim \cite{BL} developed an approach which avoids the nongradient method. They consider weakly asymmetric dynamics and perturbations of a constant profile of order $N^{-b}$ for small $b>0$, where $N^{-1}$ is the lattice spacing. This regime also gives access to low dimensions. However, their approach has two drawbacks. First, the particles jump over a mesoscopic range $M = M(N) \to \infty$. Second, it requires a spectral gap estimate, polynomial in the volume, for the full dynamics including the collisions on finite boxes. This estimate is proved in \cite{BL} only for Model I, for which the limiting equation reads $\partial_t\varphi_\ell = \partial_\ell(\varphi_\ell^2)+\Delta\varphi_\ell$ \cite[Section 2]{BL}. This equation is not of Navier--Stokes type: it has neither a convection term nor a pressure. Hence, for Model II, the derivation of the Navier--Stokes equations in \cite{BL} is conditional on a spectral gap estimate which remains open.

More recently, van Meurs, Tsunoda and Xu \cite{vMTX} replaced the mesoscopic jumps by nearest-neighbor jumps, and proved the required spectral gap estimate for a large class of velocity sets including Model I, the simplest choice of $\cV$. Their class does not cover Model II, and their limit is a system of advection--diffusion equations \cite[Section 2.3]{vMTX}, which, for Model I, does not have the form of the Navier--Stokes equations either.

To the best of our knowledge, the standard incompressible Navier--Stokes equations have therefore been derived from a lattice gas only in dimension three, and only either through the nongradient method for a specific set of 24 velocities with an implicit viscosity \cite{EMY}, or conditionally on an unproven spectral gap estimate \cite{BL}. In particular, we are not aware of any derivation in dimension two, where the scaling of \cite{EMY,QY} is intrinsically excluded, nor in dimensions $d \geq 4$, where the approach of \cite{EMY} would require a velocity set with isotropic fourth moments for which their ergodic theorem holds.

In this paper we fill this gap. We keep the simplest velocity set $\cV=\{\pm e_i;\ i=1,\ldots,d\}$ from Model I, the nearest-neighbor species exclusion and the collision dynamics of \cite{vMTX}, and add weakly asymmetric site exchanges, which exchange the occupation vectors at neighboring sites. The asymmetry of these site exchanges is given by an explicit one-site function $g_j$ (see \eqref{gj}), whose constants are essentially forced by the requirement that the macroscopic flux has the Navier--Stokes form (see Remark~\ref{r:gj}). Our main result, Theorem~\ref{t}, states that the rescaled empirical momentum converges to a classical solution of the incompressible Navier--Stokes equations, with the standard isotropic nonlinearity, a pressure term, and viscosity one; see \eqref{NS}. It also provides an explicit bound on the relative entropy with respect to the local equilibrium.

We emphasize the following features of our result: 
\begin{enumerate}
  \item It holds in \textit{every dimension} $d \geq 2$. In particular, for $d=2$ it holds on every time interval $[0,T]$, since classical solutions exist globally in time.
  \item The model is simple: $\cV$ is the simplest velocity set, and all transitions are between neighboring sites. 
  \item The result is unconditional: the required spectral gap estimate follows from that of \cite{vMTX} with minor modifications.
  \item The viscosity is explicit and isotropic, and no nongradient method or multiscale analysis is needed. Instead, the proof combines the relative entropy method with the quantitative Boltzmann--Gibbs principle of \cite{vMTX}, and the new computations are elementary.
  \item The separation of roles in our model, where the species exclusion and the collisions provide the ergodicity and the site exchanges produce convection and pressure, suggests that other macroscopic equations can be obtained in the same way by choosing other one-site functions $g_j$.
\end{enumerate}
As in \cite{BL,vMTX}, we work in a weakly asymmetric regime, in which the macroscopic velocity is of order $N^{-a}$ for small $a>0$ instead of the lattice spacing $N^{-1}$ as in \cite{EMY,QY}. This is what makes the low dimensions accessible.

This paper is organized as follows. Section~\ref{s:setting} introduces the model and states the main result. Section~\ref{s:aux} collects auxiliary computations on the invariant measures, the dynamics and the macroscopic flux. In Section~\ref{s:ent:prod}, we prove Theorem~\ref{t} using the estimates established in Section~\ref{s:BG}.

\section{Setting and main result}
\label{s:setting}

\subsection{The particle system}
\label{s:sett:ps}

As in \cite[Section 2]{vMTX}, let $\T_N^d = \{1,\ldots,N\}^d$ be the discrete torus of dimension $d \geq 2$ and $X_N := (\{0,1\}^{\cV})^{\T_N^d}$. Throughout this paper we fix the particular choice
\[
  \cV = \{\pm e_i; i=1,\ldots,d\}.
\]
For $\eta \in X_N$, $\eta_x(v) \in \{0,1\}$ denotes the occupation variable of species $v \in \cV$ at site $x \in \T_N^d$, and $\eta_x \in \{0,1\}^{\cV}$ is the occupation vector at $x$.

Next, we introduce some conventions. We assume without further mention that $N$ is large enough. Indices $i,j,k$ run over $\{1,\ldots,d\}$ and indices $\alpha,\beta$ run over $\{0,1,\ldots,d\}$. Bold symbols denote vectors in $\R^{d+1}$ and skinny symbols denote vectors in $\R^d$. In particular, $\bv := (1,v)$ for $v \in \cV$, and for $\blam \in \R^{d+1}$ we write $\blam = (\lambda_0,\lambda)$ with $\lambda = (\lambda_1,\ldots,\lambda_d) \in \R^d$. We denote by $C$ a generic positive constant which does not depend on $N$, $t$ or $x$; its value may change from line to line.

The conserved quantities of \cite{vMTX} are, for $\xi \in \{0,1\}^\cV$,
\begin{equation} \label{bI}
  I_0(\xi) := \sum_{i=1}^d \big[\xi(e_i)+\xi(-e_i)\big], \qquad
  I_i(\xi) := \xi(e_i)-\xi(-e_i), \qquad
  \bI(\xi) := \big(I_0(\xi),I(\xi)\big),
\end{equation}
where $I(\xi) := (I_1(\xi),\ldots,I_d(\xi))$. In particular, $\bI(\xi) = \sum_{v \in \cV} \bv\, \xi(v)$. Note that $I_0(\xi)$ and $I_i(\xi)$ are integers satisfying $0 \leq I_0(\xi) \leq 2d$ and $-1 \leq I_i(\xi) \leq 1$. For a configuration $\eta \in X_N$, we call $I_0(\eta_x)$, $I(\eta_x)$ and $\bI(\eta_x)$ the mass, the momentum and the mass-momentum at $x$, respectively. 

For $x \in \Z^d$, the shift $\tau_x$ acts on configurations by $(\tau_x\eta)_y := \eta_{x+y}$ and on functions by $\tau_xh(\eta) := h(\tau_x\eta)$. For a function $f$ on $\T_N^d$, we set
\begin{equation} \label{DeltaN}
  \Delta_N f(x) := N^2 \sum_{j=1}^d \big[f(x+e_j)+f(x-e_j)-2f(x)\big].
\end{equation}
We also apply this definition to $\Delta_N\eta_x(v)$ and $\Delta_N\bI(\eta_x)$ by interpreting $x \mapsto \eta_x(v)$ and $x \mapsto \bI(\eta_x)$ as functions on $\T_N^d$.

Next, we introduce notation for bonds. A bond is a pair $b=(x,y)$ of sites with $y=x+e_j$ for some $x \in \T_N^d$ and $1 \leq j \leq d$; we call $j$ the direction of $b$. Sums over $b$ run over all $dN^d$ bonds; unless stated otherwise, sums over $x$ run over $\T_N^d$ and sums over $v$ run over $\cV$. For a bond $b=(x,y)$ and $v \in \cV$, let $\eta^b$ and $\eta^{b,v}$ be the configurations obtained from $\eta$ by exchanging the occupation vectors at $x$ and $y$, and only the occupation variables of species $v$ at $x$ and $y$, respectively:
\[
  \eta_z^b := \begin{cases}
    \eta_y &\text{if } z=x, \\
    \eta_x &\text{if } z=y, \\
    \eta_z &\text{otherwise,}
  \end{cases}
  \qquad
  \eta_z^{b,v}(w) := \begin{cases}
    \eta_y(v) &\text{if } w=v \text{ and } z=x, \\
    \eta_x(v) &\text{if } w=v \text{ and } z=y, \\
    \eta_z(w) &\text{otherwise.}
  \end{cases}
\]
We also use the differences
\begin{equation} \label{bond:diff}
  \bI_b(\eta) := \bI(\eta_x)-\bI(\eta_y), \qquad
  \eta_b(v) := \eta_x(v)-\eta_y(v).
\end{equation}
Note that $\bI_b(\eta) = \sum_v \bv\,\eta_b(v)$ by \eqref{bI}.

Next, we introduce the dynamics. On $X_N$ we consider the process generated by
\begin{equation} \label{LN}
  L_N := N^2 \Big( \frac12 L_N^{\mathsf v} + L_N^{\mathsf c} + \frac12 L_N^{\mathsf s} \Big).
\end{equation}
The factor $N^2$ is the diffusive time scaling, $L_N^{\mathsf v}$ is an exclusion process for each species, $L_N^{\mathsf c}$ describes collisions, and $L_N^{\mathsf s}$ describes weakly asymmetric site exchanges. We define these three generators in turn.

The \emph{species exclusion} $L_N^{\mathsf v}$ is given by
\begin{equation} \label{LNv}
  (L_N^{\mathsf v}f)(\eta) := \sum_b \sum_{v \in \cV} \big[f(\eta^{b,v})-f(\eta)\big],
\end{equation}
where $f : X_N \to \R$ is a test function. Thus $L_N^{\mathsf v}$ exchanges the occupation variables of each species $v$ across each bond at rate one. This is the symmetric exclusion generator $L_N^{ex,s}$ of \cite[(2.10)]{vMTX}. 

The \emph{collision} generator $L_N^{\mathsf c}$ is that of \cite[(2.3)]{vMTX}, i.e.,
\begin{equation*}
  (L_N^{\mathsf c}f)(\eta) := \sum_{x \in \T_N^d} \sum_{\omega \in \cC} p(x,\omega,\eta)\big[f(\eta^{x,\omega})-f(\eta)\big],
\end{equation*}
where
\begin{align*}
  \cC &:= \big\{\omega=(v,w,v',w') \in \cV^4 : v+w=v'+w' \big\}, \\
  p(x,\omega,\eta) &:= \eta_x(v)\eta_x(w)\big(1-\eta_x(v')\big)\big(1-\eta_x(w')\big),
\end{align*}
and, for $\omega=(v_0,v_1,v_2,v_3)$, the configuration after the collision is
\[
  \eta_y^{x,\omega}(w) := \begin{cases}
    \eta_y(v_{m+2}) &\text{if } y=x \text{ and } w=v_m \text{ for some } 0 \leq m \leq 3, \\
    \eta_y(w) &\text{otherwise,}
  \end{cases}
\]
with the index $m+2$ understood modulo $4$. For the present $\cV$, $p(x,\omega,\eta)>0$ is only possible if $\{v,w\} = \{e_i,-e_i\}$ and $\{v',w'\} = \{e_k,-e_k\}$ for some $k \neq i$. Thus a collision replaces two particles with velocities $\pm e_i$ at a site by two particles with velocities $\pm e_k$, provided that the latter are both absent. Each such transition corresponds to four elements of $\cC$, and therefore occurs at rate $4$.

The \emph{site exchange} generator $L_N^{\mathsf s}$ is new. It is given by
\begin{equation*}
  (L_N^{\mathsf s} f)(\eta)
  := \sum_b p_N^{\mathsf s}(\eta_x,\eta_y,j)
        \big[f(\eta^b)-f(\eta)\big],
\end{equation*}
where $b=(x,y)$ has direction $j$, and the rates are
\begin{equation} \label{pNs}
  p_N^{\mathsf s}(\xi,\zeta,j) := 1 + 2N^{a-1} \big[g_j(\xi)-g_j(\zeta)\big],
\end{equation}
where $a \in (0,1)$ is a fixed parameter which controls the scaling of the asymmetry. The one-site functions $g_j$ are given by
\begin{equation} \label{gj}
  g_j(\xi) := I_j(\xi) \bigg\{ -\frac32 + \sum_{i \neq j}\Big(I_i(\xi)^2 - \frac12\Big)
                    + \frac{2}{d-1}\big(I_0(\xi)-d\big) \bigg\},
  \qquad 1 \leq j \leq d.
\end{equation}
Apart from the constant $-\frac32$, each term in the braces has mean zero under the uniform measure on $\{0,1\}^\cV$. While $g_j$ tends to push an $e_j$-particle in the $-e_j$ direction, the constants in \eqref{gj} are chosen such that the macroscopic flux has the Navier--Stokes form; see Remark~\ref{r:gj}. For a bond $b=(x,y)$ in direction $j$, we write $g_b$ for the difference of $g_j$ across $b$:
\begin{equation} \label{gb}
  g_b(\eta) := g_j(\eta_x)-g_j(\eta_y),
  \qquad\text{so that}\qquad
  p_N^{\mathsf s}(\eta_x,\eta_y,j) = 1+2N^{a-1}g_b(\eta).
\end{equation}

We note the obvious expansion
\begin{equation} \label{pNs:exp}
  p_N^{\mathsf s} = 1 + O(N^{a-1}).
\end{equation}
In particular, $p_N^{\mathsf s} > 0$, and thus $L_N^{\mathsf s}$ and $L_N$ are Markov generators.

The exchange rates appearing in $\frac12 L_N^{\mathsf s}$ are a special case of \cite[Section IV A, (25)--(27)]{SWK2017}. Indeed, treating each occupation vector as one state, they correspond to $w_{\xi\zeta}=1$ and $f_\xi=2N^{a-1} g_j(\xi)$ in direction $j$.

Under \eqref{LN}, each species exchange has rate $\frac12 N^2$, each permitted collision has rate $4N^2$, and the site exchange across a bond $b$ has rate $\frac12  N^2 (1 + O(N^{a-1}))$.

For later use, we split $L_N^{\mathsf s} = L_N^{\mathsf s,s}+L_N^{\mathsf s,a}$, where
\begin{align} \label{LNss}
  (L_N^{\mathsf s,s}f)(\eta)
  &:= \sum_b \big[f(\eta^b)-f(\eta)\big], \\
  (L_N^{\mathsf s,a}f)(\eta)
  &:= 2N^{a-1} \sum_b g_b(\eta) \big[f(\eta^b)-f(\eta)\big].
  \label{LNsa}
\end{align}
By Lemma~\ref{l:invmeas} below, these are the symmetric and antisymmetric parts of $L_N^{\mathsf s}$ with respect to the homogeneous product measures introduced in Section~\ref{s:sett:invmeas}. Note that $L_N^{\mathsf s,a}$ is not itself a Markov generator, because it may have negative rates. 

In comparison to the generator in \cite{vMTX}, we have divided the species exclusion rates by $2$, added site exchanges, and moved the weak asymmetry from the species exclusion to the site exchanges. The asymptotic diffusion coefficient is still $1$; see \eqref{diff:one} below. The reason that we need both $L_N^{\mathsf v}$ and $L_N^{\mathsf s,s}$ is that $L_N^{\mathsf v}$ is needed for the irreducibility of the dynamics on each microcanonical surface (see Lemma~\ref{l:invmeas}\ref{i:irr} below) and that $L_N^{\mathsf s,s}$ is needed to compensate for the negative rates of $L_N^{\mathsf s,a}$.

We denote by $\{\eta^N(t)\}_{t \geq 0}$ the process generated by $L_N$, by $\mu_t^N$ its law and by $\mu^N$ its initial distribution. We write $\P_{\mu^N}$ for the law on path space and $\E_{\mu^N}$ for the corresponding expectation.

\subsection{Invariant measures}
\label{s:sett:invmeas}

The measures introduced in this subsection are the same as in \cite[Section 2.2]{vMTX}. For $\blam \in \R^{d+1}$, let $\mu_\blam$ be the one-site measure
\begin{equation} \label{mulam}
  \mu_\blam(\xi) := \frac{e^{\blam \cdot \bI(\xi)}}{Z(\blam)},
  \qquad
  Z(\blam) := \sum_{\xi \in \{0,1\}^\cV} e^{\blam \cdot \bI(\xi)}
  = \prod_{i=1}^d (1+e^{\lambda_0+\lambda_i})(1+e^{\lambda_0-\lambda_i}),
\end{equation}
or equivalently, as in \cite[(2.7)]{vMTX},
\begin{equation} \label{mulam:prod}
  \mu_\blam(\xi) = \prod_{v \in \cV}\frac{e^{(\blam\cdot\bv)\xi(v)}}{1+e^{\blam\cdot\bv}}.
\end{equation}
Let
\[
  \mu_\blam^N(\eta) := \prod_{x \in \T_N^d}\mu_\blam (\eta_x)
\]
be the corresponding product measure. Under $\mu_\blam^N$, the occupation variables $\eta_x(v)$, $x \in \T_N^d$, $v \in \cV$, are independent Bernoulli variables with parameters $\theta(\blam \cdot \bv)$, where
\[
  \theta(\alpha) := \frac{e^\alpha}{1+e^\alpha}.
\]
The parameter $\theta(\blam \cdot \bv)$ depends on $v$ but not on $x$.

As we will demonstrate in Lemma~\ref{l:invmeas} below, for any $\blam \in \R^{d+1}$, the measure $\mu_\blam^N$ is invariant under $L_N$. Moreover, $L_N^{\mathsf v}$, $L_N^{\mathsf c}$ and $L_N^{\mathsf s,s}$ are symmetric and $L_N^{\mathsf s,a}$ is antisymmetric with respect to $\mu_\blam^N$. 

\subsection{Hydrodynamic limit}
\label{s:hydro}

Before stating our main result, we briefly discuss the hydrodynamic equations associated with the particle system.
For $\varepsilon>0$, we replace the rate in \eqref{pNs} by
\[
  p_{N,\varepsilon}^{\mathsf s}(\xi,\zeta,j) := 1 + 2(\varepsilon N)^{-1} \big[g_j(\xi)-g_j(\zeta)\big];
\]
for $\varepsilon = N^{-a}$, this is \eqref{pNs}.
Under the diffusive time scale in \eqref{LN}, we expect that the dynamics relaxes to a local equilibrium $\mu_{\blam(t,z)}$, where the chemical potential profile $\blam=\blam(t,z)$ evolves according to a viscous conservation system. The local equilibria are given by the measures $\mu_\blam$, because mass and momentum are the only conserved quantities of the dynamics; see Lemma~\ref{l:invmeas}\ref{i:irr} below.
More precisely, we define the thermodynamic map
\begin{equation} \label{bQ}
  \bQ(\blam) := E_{\mu_\blam}[\bI]
  = \sum_{v \in \cV} \bv\, \theta(\blam \cdot \bv), \qquad \blam\in\R^{d+1}.
\end{equation}
Here and below, $\nabla$, $\Delta$ and $\partial_j$ without subscript denote derivatives with respect to the spatial variable $z \in \T^d$; derivatives with respect to other variables carry a subscript, as in $\nabla_\blam$ or $\partial_{\lambda_\alpha}$. Replacing the microscopic currents by their equilibrium values, one formally obtains the evolution equation for $\blam$:
\[
  \partial_t\bQ(\blam) + \varepsilon^{-1} \sum_{j=1}^d \partial_j \bF_j(\blam) = \Delta\bQ(\blam),
\]
where, for $1\leq j\leq d$,
\begin{equation} \label{PhiF}  
  \bF_j(\blam) = \big(F_{0j}(\blam),\ldots,F_{dj}(\blam)\big) := 2\nabla_\blam \Phi_j(\blam), \qquad
  \Phi_j(\blam) := E_{\mu_\blam} [g_j].
\end{equation}
In Lemma~\ref{l:flux}\ref{i:flux:F} below we show that $\bF_j(\blam)$ is the equilibrium average of the microscopic current of the conserved quantities in the direction $e_j$, and \eqref{Phi} in Section~\ref{s:flux} gives an explicit expression for $\Phi_j$.

We show below in Lemma~\ref{l:P} that $\bLam:=\bQ^{-1}$ is well-defined on a convex open domain $\cU\subseteq\R^{d+1}$.
Therefore, in terms of the expected mass-momentum $\bq:=\bQ(\blam)$ the hydrodynamic equation reads
\[
  \partial_t\bq + \varepsilon^{-1} \sum_{j=1}^d \partial_j \bF_j\big(\bLam(\bq)\big) = \Delta\bq.
\]

The regime investigated in this paper corresponds to perturbing the homogeneous chemical potential $\blam=\bzero$ on the scale $\blam^\varepsilon=(\varepsilon^2\pi,2\varepsilon u)$ with $\varepsilon=N^{-a}$.
As we shall see in the main result, the perturbation profile evolves according to the classical solution to the incompressible Navier--Stokes equations in the scaling limit $N \to \infty$.

\subsection{Main result}
\label{s:main}

Let $(u,p) \in C^{1,3}([0,T] \times \T^d;\R^d \times \R)$ be a classical solution of the incompressible Navier--Stokes equations
\begin{equation} \label{NS}
  \partial_t u + (u \cdot \nabla)u + \nabla p = \Delta u,
  \qquad \div u=0
  \qquad \text{on } [0,T] \times \T^d.
\end{equation}
As shown in \cite{MB}, for smooth divergence-free initial data, there exists a smooth solution on $[0,T]$ for some $T>0$; if $d=2$, the solution remains smooth for all $T > 0$.
We normalize the pressure so that 
\begin{equation} \label{p:norm} 
  \int_{\T^d} p(t,z)\,dz=0 \qquad \text{for every } t\in[0,T].
\end{equation}
We define
\begin{equation} \label{blamN}
  \pi := p-\frac12|u|^2, \qquad
  \blam^N := (N^{-2a}\pi,2N^{-a} u).
\end{equation}
The associated local equilibrium is
\begin{equation} \label{nutN}
  \nu_t^N(\eta) := \prod_{x \in \T_N^d} \mu_{\blam^N(t,N^{-1}x)} (\eta_x).
\end{equation}

For probability measures $\mu,\nu$ on $X_N$ with $\nu$ of full support, we use the relative entropy
\[
  H(\mu | \nu) := \sum_{\eta \in X_N}\mu(\eta)\log\frac{\mu(\eta)}{\nu(\eta)}.
\] The regularity notation $C^{1,3}$ is that of \cite[Theorem 2.7]{vMTX}; it means continuously differentiable once in time and three times in space.

The following theorem is the main result of this paper.\par\nopagebreak[4]

\begin{thm}[Main] \label{t} 
Let $d \geq 2$, $T < \infty$ and
\begin{equation} \label{a}
  0 < a < \frac d{2d^2+3d+2}.
\end{equation} 
Let $(u,p) \in C^{1,3}([0,T] \times \T^d;\R^d \times \R)$ be a classical solution of \eqref{NS} with normalized pressure as in \eqref{p:norm}, and let $\nu_t^N$ be given by \eqref{blamN}--\eqref{nutN}. Let $\mu^N$ be an initial distribution and $\mu_t^N$ be the law of the process $\eta^N(t)$ generated from it by $L_N$. If there exists $C_0 > 0$ such that $H(\mu^N | \nu_0^N) \leq C_0 N^{d-2a}$ for all $N$ large enough, then there exist $C < \infty$ and $\delta > 0$ such that for all $N$ large enough
\begin{equation} \label{Ht:bound}
  \sup_{0 \leq t \leq T} H(\mu_t^N | \nu_t^N)
  \leq C\big[H(\mu^N | \nu_0^N)+N^{d-2a-\delta}\big].
\end{equation}
Moreover, if
\begin{equation*}
  H(\mu^N | \nu_0^N) = o(N^{d-2a}),
\end{equation*}
then
\begin{equation} \label{Ht}
  \sup_{0 \leq t \leq T} H(\mu_t^N | \nu_t^N) = o(N^{d-2a}),
\end{equation}
and for every $t \in [0,T]$ and continuous $\psi : \T^d \to \R^d$,
\begin{equation} \label{LLN}
  N^{a-d}\sum_{x \in \T_N^d}
    \psi\Big(\frac xN\Big) \cdot I(\eta_x^N(t))
  \longrightarrow \int_{\T^d}\psi(z)\cdot u(t,z)\,dz
  \qquad \text{in } L^1(\P_{\mu^N}).
\end{equation}

\end{thm}

\begin{rem}
One may take $\delta$ in \eqref{Ht:bound} as in \eqref{delta}. We interpret \eqref{LLN} as a fixed-time law of large numbers.
\end{rem}

\section{Auxiliary computations}
\label{s:aux}

In this section we collect properties of the thermodynamic map, the dynamics, the spectral gap estimate on boxes, and the computation of the macroscopic flux.

\subsection{The thermodynamic map}
\label{s:aux:Q}

We recall the thermodynamic map $\bQ$ from \eqref{bQ}. Here and below, $E_\nu$ and $\operatorname{Cov}_\nu$ denote expectation and covariance with respect to a measure $\nu$, and $\langle f,h \rangle_\nu := E_\nu[fh]$. For every $h : \{0,1\}^\cV \to \R$, we have
\begin{equation} \label{dlam}
  \partial_{\lambda_\alpha} E_{\mu_\blam}[h] = \operatorname{Cov}_{\mu_\blam}(I_\alpha,h).
\end{equation}
Indeed, by \eqref{mulam}, $\partial_{\lambda_\alpha} \log \mu_\blam(\xi) = I_\alpha(\xi)-\partial_{\lambda_\alpha} \log Z(\blam)$, where
\begin{equation} \label{pfzv}
  \partial_{\lambda_\alpha} \log Z(\blam)
  = \sum_{\xi \in \{0,1\}^\cV} I_\alpha(\xi) \frac{ e^{\blam \cdot \bI(\xi)} }{Z(\blam)}
  = E_{\mu_\blam}[I_\alpha].
\end{equation}
Hence $\partial_{\lambda_\alpha} E_{\mu_\blam}[h] = \sum_\xi h(\xi)\,\partial_{\lambda_\alpha}\mu_\blam(\xi) = E_{\mu_\blam}\big[h\,(I_\alpha-E_{\mu_\blam}[I_\alpha])\big] = \operatorname{Cov}_{\mu_\blam}(I_\alpha,h)$. In particular, $\nabla_\blam\bQ(\blam) = \big(\operatorname{Cov}_{\mu_\blam}(I_\alpha,I_\beta)\big)_{\alpha\beta}$ is the covariance matrix of $\bI$ under $\mu_\blam$.

For the present choice of $\cV$, the range of $\bQ$ can be given explicitly. Let
\begin{equation*}
  \cU := \Big\{ \bq = (q_0,q_1,\ldots,q_d) \in \R^{d+1} : \max_{1 \leq i \leq d} |q_i| < 1, \ \sum_{i=1}^d |q_i| < q_0 < 2d - \sum_{i=1}^d |q_i| \Big\}.
\end{equation*}

\begin{lem} \label{l:P}
\begin{enumerate}[label=(\roman*), ref=(\roman*)]
  \item \label{i:P:hull} $\cU$ is the interior of the convex hull of $\{\bI(\xi) : \xi \in \{0,1\}^\cV\}$.
  \item \label{i:P:pd} $\nabla_\blam\bQ(\blam)$ is positive definite for every $\blam \in \R^{d+1}$.
  \item \label{i:P:diffeo} $\bQ$ is a diffeomorphism from $\R^{d+1}$ onto $\cU$.
\end{enumerate}
\end{lem}

\begin{proof}
\ref{i:P:hull}: For each $i$, the pair $(m_i,z_i) := (\xi(e_i)+\xi(-e_i), \xi(e_i)-\xi(-e_i))$ takes the values $(0,0)$, $(1,1)$, $(1,-1)$ and $(2,0)$, whose convex hull is the square $\{(m,z) : |z| \leq m \leq 2-|z|\}$. Since $\bI(\xi) = (\sum_i m_i, z_1,\ldots,z_d)$ and the pairs vary independently, the convex hull of the values of $\bI$ is the set of $\bq$ for which there exist $m_1,\ldots,m_d$ with $|q_i| \leq m_i \leq 2-|q_i|$ and $\sum_i m_i = q_0$. Such $m_i$ exist if and only if $|q_i| \leq 1$ for all $i$ and $\sum_i |q_i| \leq q_0 \leq 2d - \sum_i |q_i|$. This polytope has nonempty interior, which is given by the strict inequalities, i.e., by $\cU$.

\ref{i:P:pd}: By \eqref{dlam}, $\bw \cdot \nabla_\blam\bQ(\blam)\bw = \operatorname{Var}_{\mu_\blam}(\bw \cdot \bI)$ for $\bw \in \R^{d+1}$. Since $\mu_\blam$ has full support and $\bI$ takes the values $\bzero$ and $\bv$, $v \in \cV$, this variance vanishes only if $\bw \cdot \bv = 0$ for all $v \in \cV$, i.e., $w_0 \pm w_i = 0$ for all $i$, i.e., $\bw = \bzero$.

\ref{i:P:diffeo}: The measures $\mu_\blam$, $\blam \in \R^{d+1}$, form an exponential family with sufficient statistic $\bI$. Its natural parameter space is $\R^{d+1}$, because $Z(\blam)<\infty$ for all $\blam$. Hence the family is regular, and thus steep. By \ref{i:P:pd}, the values of $\bI$ are not contained in an affine hyperplane, i.e., the family is minimal. Therefore, by \cite[Theorem 3.6]{Brown}, $\bQ$ is a homeomorphism from $\R^{d+1}$ onto the interior of the convex hull of the values of $\bI$, which equals $\cU$ by \ref{i:P:hull}. Finally, $\bQ$ is smooth, and by \ref{i:P:pd} and the inverse function theorem, so is its inverse.
\end{proof}

By Lemma~\ref{l:P}, the inverse $\bLam := \bQ^{-1} : \cU \to \R^{d+1}$ is smooth. For $\bq \in \cU$ we set
\begin{equation*}
  \nu_\bq^N := \mu_{\bLam(\bq)}^N.
\end{equation*}
We also introduce the special point
\[
  \bq_* := \bQ(\bzero) = (d,0,\ldots,0) \in \cU.
\]
Note that $\nu_{\bq_*}^N = \mu_\bzero^N$.

\subsection{Properties of the dynamics}
\label{s:aux:dyn}

Elementary computations yield, for $x \in \T_N^d$ and $v \in \cV$, 
\begin{align} \label{pfzz}
  L_N^{\mathsf v}\big(\eta_x(v)\big)
  &= \sum_{j=1}^d \big( \eta_{x + e_j} + \eta_{x - e_j} - 2 \eta_x \big)(v) = \frac1{N^2} \Delta_N \eta_x(v), \\\label{pfzy}
  L_N^{\mathsf s,s}\big(\eta_x(v)\big)
  &= \frac1{N^2} \Delta_N \eta_x(v) = L_N^{\mathsf v}\big(\eta_x(v)\big), \\\label{pfzx}
  L_N^{\mathsf s,a}\big(\eta_x(v)\big)
  &= 2N^{a-1} \sum_{j=1}^d \Big[ \big( \eta_{x - e_j} (v) - \eta_x (v) \big) \big( g_j(\eta_{x - e_j} ) - g_j( \eta_x) \big) \\\notag
  & \qquad \qquad - \big( \eta_x (v) - \eta_{x + e_j} (v) \big) \big( g_j(\eta_x ) - g_j( \eta_{x + e_j}) \big) \Big].
\end{align}

For $\bi \in \R^{d+1}$, let
\[
  X_N^\bi := \Big\{\eta \in X_N : \frac1{N^d}\sum_{x \in \T_N^d}\bI(\eta_x) = \bi \Big\}
\]
be the microcanonical surface. We only consider the finite set of values $\bi$ for which $X_N^\bi \neq \emptyset$. Note that $X_N = \cup_\bi X_N^\bi$. 
By \cite[(2.9)]{vMTX} (or directly from \eqref{mulam}), $\mu_\blam^N(\eta) = Z(\blam)^{-N^d}\exp\big(\blam\cdot\sum_x\bI(\eta_x)\big)$ depends on $\eta$ only through $\sum_x\bI(\eta_x)$. Hence the conditional measure $\mu_\blam^N(\,\cdot\,|\,X_N^\bi)$ is the uniform measure on $X_N^\bi$.

\begin{lem} \label{l:invmeas}
Let $\mu$ be either $\mu_\blam^N$ for some $\blam \in \R^{d+1}$, or the uniform measure on $X_N^\bi$ for some $\bi$. Adjoints are taken in $L^2(\mu)$. Then:
\begin{enumerate}[label=(\roman*), ref=(\roman*)]
  \item \label{i:cons} Every transition of $L_N$ preserves the total mass-momentum $\sum_{x}\bI(\eta_x)$.
  \item \label{i:irr} For every $\bi$, $L_N$ is irreducible on $X_N^\bi$.
  \item \label{i:inv} $\mu$ is invariant under $L_N$.
  \item \label{i:adj:sym} $L_N^{\mathsf v}$, $L_N^{\mathsf c}$ and $L_N^{\mathsf s,s}$ are self-adjoint.
  \item \label{i:adj:sa} $(L_N^{\mathsf s,a})^* = -L_N^{\mathsf s,a}$.
  \item \label{i:diff:vs} $L_N^{\mathsf v}\bI(\eta_x) = L_N^{\mathsf s,s}\bI(\eta_x) = N^{-2}\Delta_N \bI(\eta_x)$ for every $x \in \T_N^d$.
  \item \label{i:diff:c} $L_N^{\mathsf c}\bI(\eta_x) = \bzero$ for every $x \in \T_N^d$.
\end{enumerate}
\end{lem}

By \ref{i:diff:vs}--\ref{i:diff:c},
\begin{equation} \label{diff:one}
  N^2\big(\tfrac12 L_N^{\mathsf v}+L_N^{\mathsf c}+\tfrac12 L_N^{\mathsf s,s}\big)\bI(\eta_x) = \Delta_N\bI(\eta_x).
\end{equation}
In this sense, the diffusion coefficient in \eqref{LN} is one.

\begin{proof}
We first prove \ref{i:cons}. Then we prove the adjoint identities \ref{i:adj:sym}--\ref{i:adj:sa} for $\mu = \mu_\blam^N$, extend them to the uniform measures on microcanonical surfaces, and deduce \ref{i:inv} from them. Finally, we prove \ref{i:irr} and \ref{i:diff:vs}--\ref{i:diff:c}.

\ref{i:cons}: A species exchange moves at most one particle to a neighboring site, and a site exchange swaps the occupation vectors at two sites; both preserve $\sum_x \bI(\eta_x)$. A collision $\omega=(v,w,v',w')$ at $x$ even preserves $\bI(\eta_x)$ itself.

\ref{i:adj:sym}--\ref{i:adj:sa} for $\mu=\mu_\blam^N$: For $L_N^{\mathsf v}$ and $L_N^{\mathsf c}$, \ref{i:adj:sym} is proved in \cite[Section 2.2 and Appendix A]{vMTX}. For $L_N^{\mathsf s,s}$ in \ref{i:adj:sym} and for \ref{i:adj:sa}, fix a bond $b$. The map $\eta \mapsto \eta^b$ is an involution of $X_N$ which preserves the product measure $\mu_\blam^N$. Moreover, $g_b(\eta^b) = -g_b(\eta)$. The change of variables $\eta \mapsto \eta^b$ therefore gives, for all $f,h : X_N \to \R$,
\begin{align} \label{adjw}
  E_\mu\big[h(\eta)\big(f(\eta^b)-f(\eta)\big)\big] &= E_\mu\big[\big(h(\eta^b)-h(\eta)\big)f(\eta)\big], \\
  E_\mu\big[h(\eta)g_b(\eta)\big(f(\eta^b)-f(\eta)\big)\big] &= -E_\mu\big[g_b(\eta)\big(h(\eta^b)+h(\eta)\big)f(\eta)\big]. \notag
\end{align}
Summing the first identity over $b$ yields \ref{i:adj:sym} for $L_N^{\mathsf s,s}$. For \ref{i:adj:sa}, we sum the second identity over $b$ and use that on the torus
\[
  \sum_b g_b(\eta) = \sum_{j=1}^d \sum_{x \in \T_N^d}\big[g_j(\eta_x)-g_j(\eta_{x+e_j})\big] = 0.
\]
This gives, for the adjoint in $L^2(\mu)$,
\[
  (L_N^{\mathsf s,a})^*h(\eta) = -2N^{a-1}\sum_b g_b(\eta)\big(h(\eta^b)+h(\eta)\big) = -2N^{a-1}\sum_b g_b(\eta)\big(h(\eta^b)-h(\eta)\big),
\]
which equals $-L_N^{\mathsf s,a}h(\eta)$.

Next, we extend \ref{i:adj:sym}--\ref{i:adj:sa} to the uniform measures on microcanonical surfaces. Let $L$ be any of the four operators in \ref{i:adj:sym}--\ref{i:adj:sa}. By \ref{i:cons}, a transition of $L$ starts in $X_N^\bi$ if and only if it ends in $X_N^\bi$. Hence $L(f\bone_{X_N^\bi}) = \bone_{X_N^\bi}Lf$ for every $f$. Since the uniform measure on $X_N^\bi$ is $\mu_\blam^N(\,\cdot\,|\,X_N^\bi)$, the adjoint identities for $\mu_\blam^N$ imply those for the uniform measure on $X_N^\bi$.

\ref{i:inv}: By \ref{i:adj:sym}--\ref{i:adj:sa}, the adjoint of $L_N$ in $L^2(\mu)$ satisfies $L_N^*\bone = N^2\big(\frac12 L_N^{\mathsf v}+L_N^{\mathsf c}+\frac12 L_N^{\mathsf s,s}-\frac12 L_N^{\mathsf s,a}\big)\bone = 0$.

\ref{i:irr}: By \eqref{pNs:exp}, every transition of $\frac12 L_N^{\mathsf v}+L_N^{\mathsf c}$ has a positive rate under $L_N$. It therefore suffices to show that the transitions of $L_N^{\mathsf v}+L_N^{\mathsf c}$ connect any two configurations in $X_N^\bi$. This follows from the proof of \cite[Proposition 2.6(ii)]{vMTX}, which is carried out there on the box $\Lambda_M$; the argument uses only the connectedness of the underlying graph and its number of sites, so it applies verbatim on $\T_N^d$.

\ref{i:diff:vs}--\ref{i:diff:c}: Item \ref{i:diff:vs} follows from \eqref{pfzz}--\eqref{pfzy}, since $\bI(\eta_x)$ is linear in $(\eta_x(v))_{v \in \cV}$. Item \ref{i:diff:c} is \cite[Lemma 2.1]{vMTX}; it also follows from the proof of \ref{i:cons}.
\end{proof}

\subsection{Spectral gap on boxes}
\label{s:aux:sg}

For the Boltzmann--Gibbs principle in Section~\ref{s:BG}, we need the spectral gap of the dynamics restricted to boxes, as in \cite[Section 2.4]{vMTX}. For an integer $M \geq 1$, let
\[
  \Lambda_M := \big\{x \in \Z^d : |x_i| \leq M \text{ for } i=1,\ldots,d \big\}
\]
be the box of size $2M+1$ centered at $0$. Note that $|\Lambda_M| = (2M+1)^d$ and that $\Lambda_M$ can be embedded into $\T_N^d$ if $N \geq 2M+1$. For $\eta \in \{0,1\}^{\Lambda_M \times \cV}$, let
\[
  \bI^M(\eta) := \frac1{|\Lambda_M|}\sum_{z \in \Lambda_M}\bI(\eta_z)
\]
be the averaged mass-momentum, and let $D_M$ be the set of its values. For $\bi \in D_M$, the microcanonical surface and the microcanonical measure are
\[
  Y_M^\bi := \big\{ \eta \in \{0,1\}^{\Lambda_M \times \cV} : \bI^M(\eta) = \bi \big\},
  \qquad
  \nu_{M,\bi} := \text{the uniform measure on } Y_M^\bi.
\]
As in \cite[(2.20)]{vMTX}, $\nu_{M,\bi} = \nu_\bq^N(\,\cdot\,|\,Y_M^\bi)$ for every $\bq \in \cU$. The restrictions of several generators to $\Lambda_M$ are
\begin{align} \label{LMv}
  (L_M^{\mathsf v}f)(\eta)
  &:= \sum_{b \subset \Lambda_M} \sum_{v \in \cV} \big[f(\eta^{b,v})-f(\eta)\big], \\ \label{LMc}
  (L_M^{\mathsf c}f)(\eta)
  &:= \sum_{x \in \Lambda_M} \sum_{\omega \in \cC} p(x,\omega,\eta)\big[f(\eta^{x,\omega})-f(\eta)\big], \\ \notag
  (L_M^{\mathsf s,s}f)(\eta)
  &:= \sum_{b \subset \Lambda_M} \big[f(\eta^b)-f(\eta)\big],
\end{align}
where $b \subset \Lambda_M$ means that both sites of $b$ lie in $\Lambda_M$.

\begin{rem}
The antisymmetry in Lemma~\ref{l:invmeas}\ref{i:adj:sa} relies on $\sum_b g_b = 0$, which holds on the torus but not for the restriction to the box $\Lambda_M$. Therefore, we do not use its localized version.
\end{rem}

\begin{lem} \label{l:sg}
Let $\kappa := (2d+1)d+2$. There exists $C = C(d)  < \infty$ such that for all $M \geq 1$, $\bi \in D_M$ and $f : Y_M^\bi \to \R$,
\begin{equation} \label{sg}
  \begin{aligned}
    E_{\nu_{M,\bi}}\Big[\big(f-E_{\nu_{M,\bi}}[f]\big)^2\Big]
    &\leq CM^\kappa \big\langle f,-(L_M^{\mathsf v}+L_M^{\mathsf c})f \big\rangle_{\nu_{M,\bi}} \\
    &\leq 2CM^\kappa
    \big\langle f,-\big(\tfrac12 L_M^{\mathsf v}+L_M^{\mathsf c}+\tfrac12 L_M^{\mathsf s,s}\big)f \big\rangle_{\nu_{M,\bi}}.
  \end{aligned}
\end{equation}
\end{lem}

\begin{proof}
The first inequality in \eqref{sg} is the spectral gap estimate \cite[Proposition 2.6(ii)]{vMTX}. To prove the second inequality, we write
\[
  \frac12 L_M^{\mathsf v}+L_M^{\mathsf c}+\frac12 L_M^{\mathsf s,s}
  = \frac12(L_M^{\mathsf v}+L_M^{\mathsf c})+\frac12 L_M^{\mathsf c}+\frac12 L_M^{\mathsf s,s}.
\]
The Dirichlet form of $L_M^{\mathsf c}$ with respect to $\nu_{M,\bi}$ is nonnegative by \cite[(5.2)]{vMTX}. Each site exchange $\eta \mapsto \eta^b$ with $b \subset \Lambda_M$ is an involution of $Y_M^\bi$, and $\nu_{M,\bi}$ is uniform. Hence, as in \eqref{adjw},
\[
  \big\langle f,-L_M^{\mathsf s,s}f \big\rangle_{\nu_{M,\bi}}
  = \frac12 \sum_{b \subset \Lambda_M}
    E_{\nu_{M,\bi}}\Big[\big(f(\eta^b)-f(\eta)\big)^2\Big] \geq 0.
\]
This proves the second inequality in \eqref{sg}.
\end{proof}

\subsection{The macroscopic flux}
\label{s:flux}

For $0 \leq \alpha \leq d$, $1 \leq j \leq d$ and $\xi,\zeta \in \{0,1\}^\cV$, we set
\begin{equation} \label{J}
  J_{\alpha j}(\xi,\zeta)
  := \big[I_\alpha(\xi)-I_\alpha(\zeta)\big]
     \big[g_j(\xi)-g_j(\zeta)\big],
  \qquad
  \bJ_j(\xi,\zeta) := \big(J_{0j}(\xi,\zeta),\ldots,J_{dj}(\xi,\zeta)\big).
\end{equation}
For a bond $b=(x,y)$ in direction $j$, we have $\bJ_j(\eta_x,\eta_y) = g_b(\eta)\bI_b(\eta)$ by \eqref{bond:diff} and \eqref{gb}. The quantity $N^{a-1} J_{\alpha j}(\eta_x,\eta_y)$ is the antisymmetric part of the current of $I_\alpha$ across $b$ in the direction $e_j$. Indeed, a site exchange across $b$ transfers the amount $I_{b,\alpha}(\eta)$ from $x$ to $y$, where $I_{b,\alpha}$ is the $\alpha$-th component of $\bI_b$, and it occurs at rate $\frac12 p_N^{\mathsf s}(\eta_x,\eta_y,j)$ under $\frac12 L_N^{\mathsf s}$. By \eqref{gb}, the expected current of $I_\alpha$ from $x$ to $y$ due to $\frac12 L_N^{\mathsf s}$ is therefore
\[
  \frac12 I_{b,\alpha}(\eta)
  + N^{a-1} g_b(\eta) I_{b,\alpha}(\eta)
  = \frac12 I_{b,\alpha}(\eta)
  + N^{a-1} J_{\alpha j}(\eta_x,\eta_y).
\]
The first term is a discrete gradient and contributes to the diffusion. More precisely, by  Lemma~\ref{l:invmeas}\ref{i:diff:vs}--\ref{i:diff:c} and \eqref{pfzx},
\begin{align} \notag 
  L_N \bI(\eta_x)
  &= N^2 \Big( \frac12 L_N^{\mathsf v} + L_N^{\mathsf c} + \frac12 L_N^{\mathsf s,s} + \frac12 L_N^{\mathsf s,a} \Big) \bI(\eta_x) \\\notag
  &= \Delta_N \bI(\eta_x)
    + N^{1+a} \sum_{j=1}^d \big[\bJ_j(\eta_{x-e_j},\eta_x)-\bJ_j(\eta_x,\eta_{x+e_j})\big].
\end{align}
The second term is a discrete divergence of size $N^a$. Its macroscopic contribution is given by the fluxes $\bF_j$ in \eqref{PhiF}; see Lemma~\ref{l:flux}\ref{i:flux:F} below. For a vector-valued function such as $\bF_j$, we use the Jacobian $(\nabla_\blam \bF_j)_{\alpha\beta} := \partial_{\lambda_\beta}F_{\alpha j}$.

\begin{lem} \label{l:flux}
Let $1 \leq j \leq d$, and write $\blam = (\lambda_0,\lambda) \in \R^{d+1}$.
\begin{enumerate}[label=(\roman*), ref=(\roman*)]
  \item \label{i:flux:F} For every $\blam \in \R^{d+1}$ and $0 \leq \alpha \leq d$,
  \begin{equation} \label{F:Phi}
    E_{\mu_\blam \otimes \mu_\blam}[J_{\alpha j}]
    = 2\operatorname{Cov}_{\mu_\blam}(I_\alpha,g_j)
    = F_{\alpha j}(\blam).
  \end{equation}
  In particular, $\nabla_\blam \bF_j$ is symmetric.
  \item \label{i:flux:exp} There exists a neighborhood $\cO$ of $\blam = \bzero$ such that, on $\cO$,
  \begin{equation} \label{Phi:exp}
    \Phi_j(\blam)
    = -\frac34\lambda_j+\frac12\lambda_0\lambda_j
      +\frac1{16}\lambda_j|\lambda|^2+\cR_j(\blam),
  \end{equation}
  where
  \begin{equation} \label{Phi:R}
    \begin{aligned}
      |\cR_j| &\leq C\big(\lambda_0^2|\lambda|+|\lambda_0||\lambda|^3+|\lambda|^5\big), \\
      |\partial_{\lambda_0}\cR_j|
      &\leq C\big(|\lambda_0||\lambda|+|\lambda|^3\big), \\
      |\nabla_\lambda\cR_j|
      &\leq C\big(\lambda_0^2+|\lambda_0||\lambda|^2+|\lambda|^4\big).
    \end{aligned}
  \end{equation}
  \item \label{i:flux:Q} $\nabla_\blam\bQ(\bzero) = \diag(\frac d2, \frac12,\ldots, \frac12)$ and $\nabla_\blam^2\bQ(\bzero)=0$.
\end{enumerate}
\end{lem}

\begin{proof}
\ref{i:flux:F}: Expanding the product in \eqref{J} under $\mu_\blam \otimes \mu_\blam$, we obtain
\[
  E_{\mu_\blam \otimes \mu_\blam}[J_{\alpha j}]
  = 2E_{\mu_\blam}[I_\alpha g_j]-2E_{\mu_\blam}[I_\alpha]E_{\mu_\blam}[g_j]
  = 2\operatorname{Cov}_{\mu_\blam}(I_\alpha,g_j).
\]
By \eqref{dlam} and \eqref{PhiF}, $2\operatorname{Cov}_{\mu_\blam}(I_\alpha,g_j) = 2\partial_{\lambda_\alpha}\Phi_j(\blam) = F_{\alpha j}(\blam)$. Consequently, $\partial_{\lambda_\beta}F_{\alpha j} = 2\partial_{\lambda_\beta}\partial_{\lambda_\alpha}\Phi_j$ is symmetric in $\alpha,\beta$.

\ref{i:flux:exp}: Let
\[
  \bar\theta(\alpha) := \theta(\alpha)-\frac12 = \frac12\tanh\frac\alpha2
  = \frac\alpha4-\frac{\alpha^3}{48}+O(\alpha^5).
\]
Under $\mu_\blam$, the centered occupation variables $\bar\xi(v) := \xi(v)-\frac12 \in \{\pm\frac12\}$ are independent with means $\bar\theta(\blam\cdot\bv)$. For $v = \pm e_i$ we have $\blam\cdot\bv = \lambda_0 \pm \lambda_i$, and we write
\begin{equation} \label{pfzw}
  \bar\theta_i^\pm := \bar\theta(\lambda_0\pm\lambda_i).
\end{equation}
Since $\bar\xi(v)^2 = \frac14$, the quantities in the expression of $g_j(\xi)$ in \eqref{gj} are multivariate polynomials in $\{ \bar\xi(v) \}_v$ of degree at most one in each variable:
\[
  I_i = \bar\xi(e_i)-\bar\xi(-e_i), \qquad
  I_i^2-\frac12 = -2\bar\xi(e_i)\bar\xi(-e_i), \qquad
  I_0-d = \sum_{i=1}^d\big[\bar\xi(e_i)+\bar\xi(-e_i)\big].
\]
Moreover, $I_j[\bar\xi(e_j)+\bar\xi(-e_j)] = \bar\xi(e_j)^2-\bar\xi(-e_j)^2 = 0$. Hence,
\[
  g_j = \big[\bar\xi(e_j)-\bar\xi(-e_j)\big]
        \bigg\{-\frac32+\sum_{i \neq j}\Big(-2\bar\xi(e_i)\bar\xi(-e_i) + \frac2{d-1}\big[\bar\xi(e_i)+\bar\xi(-e_i)\big]\Big)\bigg\}.
\]
Each monomial is a product of distinct independent variables. Hence $\Phi_j$ is obtained by replacing $\bar\xi(\pm e_i)$ by $\bar\theta_i^\pm$:
\begin{equation} \label{Phi}
  \Phi_j(\blam)
  = \big(\bar\theta_j^+-\bar\theta_j^-\big)
    \bigg\{-\frac32+\sum_{i \neq j}\Big(\frac2{d-1}\big(\bar\theta_i^++\bar\theta_i^-\big)-2\bar\theta_i^+\bar\theta_i^-\Big)\bigg\}.
\end{equation}
The expansion of $\bar\theta$ above gives
\begin{equation} \label{theta:exp}
  \begin{aligned}
    \bar\theta_i^+-\bar\theta_i^-
    &= \frac{\lambda_i}{2}-\frac{3\lambda_0^2\lambda_i+\lambda_i^3}{24}+O\big(|\blam|^5\big), \\
    \bar\theta_i^++\bar\theta_i^-
    &= \frac{\lambda_0}{2}-\frac{\lambda_0^3+3\lambda_0\lambda_i^2}{24}+O\big(|\blam|^5\big), \\
    -2\bar\theta_i^+\bar\theta_i^-
    &= \frac{\lambda_i^2-\lambda_0^2}{8}+O\big(|\blam|^4\big).
  \end{aligned}
\end{equation}
Since the sum over $i \neq j$ has $d-1$ terms, the braces in \eqref{Phi} equal $-\frac32+\lambda_0+\frac18\sum_{i\neq j}\lambda_i^2$ up to terms of order $\lambda_0^2+|\lambda_0||\lambda|^2+|\lambda|^4$. Multiplying by $\frac12 {\lambda_j} - \frac1{24} {\lambda_j^3}$ yields the three displayed terms in \eqref{Phi:exp}; note that $-\frac32\cdot(-\frac1{24} {\lambda_j^3}) = \frac1{16} {\lambda_j^3}$ completes $\frac1{16}\lambda_j\sum_{i\neq j}\lambda_i^2$ to $\frac1{16}\lambda_j|\lambda|^2$.

To bound the remainder and its derivatives, note that $\bar\theta_j^+-\bar\theta_j^-$ is an odd function of $\lambda_j$, while $\bar\theta_i^++\bar\theta_i^-$ and $\bar\theta_i^+\bar\theta_i^-$ are even functions of $\lambda_i$. Since $\bar\theta$ is analytic, it follows that $\Phi_j = \lambda_j G_j(\lambda_0,\lambda_1^2,\ldots,\lambda_d^2)$ with $G_j$ analytic near $\bzero$. After subtracting the displayed terms, every remaining monomial of $G_j$ contains either $\lambda_0^2$, or $\lambda_0\lambda_i^2$, or $\lambda_i^2\lambda_k^2$ for some $i,k$. Hence,
\begin{equation} \label{Phi:R:exp}
  \cR_j
  = \lambda_0^2\lambda_j A_j
    +\lambda_0\lambda_j\sum_{i=1}^d\lambda_i^2 B_{ji}
    +\lambda_j\sum_{i,k=1}^d\lambda_i^2\lambda_k^2 C_{jik},
\end{equation}
with analytic coefficient functions $A_j,B_{ji},C_{jik}$ whose values and first derivatives are bounded on a neighborhood $\cO$ of $\bzero$. Differentiation gives \eqref{Phi:R}.

\ref{i:flux:Q}: This follows from a simple computation; see the proof of \cite[Lemma 3.1]{vMTX} for details.
\end{proof}

Next we evaluate these quantities for the profile $\blam^N$ in \eqref{blamN} and for
\begin{equation*}
  \bq^N := \bQ(\blam^N).
\end{equation*}

\begin{prop} \label{p:res}
Uniformly on $[0,T] \times \T^d$,
\begin{align} \label{F:exp}
  q_0^N &= d+\frac d2N^{-2a}\pi+O(N^{-4a}),
  \qquad q_i^N = N^{-a} u_i+O(N^{-3a}), \\
  F_{0j}(\blam^N) &= 2N^{-a} u_j+O(N^{-3a}),  \notag \\
  F_{ij}(\blam^N)
  &= -\frac32\delta_{ij}
     +N^{-2a}\big\{u_i u_j+(\pi+\tfrac12|u|^2)\delta_{ij}\big\}
     +O(N^{-4a}).  \notag
\end{align}
Consequently, the residual
\begin{equation} \label{R}
  \bR^N := \partial_t\bq^N-\Delta\bq^N
       + N^a \sum_{j=1}^d\partial_j\bF_j(\blam^N)
\end{equation}
satisfies
\begin{equation} \label{R:bound}
  R_0^N=O(N^{-2a}), \qquad R_i^N=O(N^{-3a}), \qquad 1 \leq i \leq d.
\end{equation}
All these bounds remain valid after applying any fixed number of time and space derivatives, provided that the corresponding derivatives of the solution $(u,p)$ of \eqref{NS} are continuous.
\end{prop}

\begin{proof}
Note from $\blam^N = (N^{-2a}\pi,2N^{-a} u)$ that $\lambda_0^N = O(N^{-2a})$ and $|\lambda^N| = O(N^{-a})$. Recall $\bar\theta_i^\pm$ from \eqref{pfzw}.

By \eqref{bQ}, $q_0 = d+\sum_i(\bar\theta_i^++\bar\theta_i^-)$ and $q_i = \bar\theta_i^+-\bar\theta_i^-$. Hence \eqref{theta:exp} gives the first line of \eqref{F:exp}. By \eqref{F:Phi}, \eqref{Phi:exp} and \eqref{Phi:R},
\begin{align*}
  F_{0j} &= 2\partial_{\lambda_0}\Phi_j = \lambda_j+O\big(|\lambda_0||\lambda|+|\lambda|^3\big), \\
  F_{ij} &= 2\partial_{\lambda_i}\Phi_j
  = -\frac32\delta_{ij}+\lambda_0\delta_{ij}
     +\frac18\big(|\lambda|^2\delta_{ij}+2\lambda_i\lambda_j\big)
     +O\big(\lambda_0^2+|\lambda_0||\lambda|^2+|\lambda|^4\big).
\end{align*}
Substituting $\blam = \blam^N$ proves \eqref{F:exp}.

Next we show that the same powers of $N^{-a}$ hold for the time and space derivatives. To see this, we count $\lambda_0$ with weight $2$ and each $\lambda_i$ with weight $1$. By \eqref{theta:exp} and \eqref{Phi:R:exp}, each remainder above is an analytic function of $\blam$ near $\bzero$ whose Taylor monomials have weighted degree at least $k$, where $N^{-ka}$ is the claimed order. For such a function $f$, the function $s \mapsto f(s^2\pi,2su)$ is analytic and vanishes to order $k$ at $s=0$. Hence it factorizes as
\[
  f\big(N^{-2a}\pi,2N^{-a}u\big) = N^{-ka}\,\tilde f\big(N^{-a},\pi,u\big)
\]
with $\tilde f$ analytic. The prefactor $N^{-ka}$ does not depend on $(t,x)$. Therefore, all time and space derivatives fall on $\tilde f(N^{-a},\pi(t,x),u(t,x))$, and they are bounded in terms of the corresponding derivatives of $\pi$ and $u$.

Finally, we compute the residual. Using the expansions obtained above, we get for the mass equation
\[
  R_0^N 
  = N^a\, 2N^{-a} \sum_{j=1}^d \partial_j u_j + O(N^{-2a})
  = 2 \div u +   O(N^{-2a})
  = O(N^{-2a}).
\]
For the momentum equation, by \eqref{NS} with $p = \pi + \frac12 |u|^2$,
\[
  R_i^N
  = N^{-a}\bigg\{\partial_tu_i-\Delta u_i
       +\sum_{j=1}^d\partial_j(u_i u_j)
       +\partial_i(\pi+\tfrac12|u|^2)\bigg\} + O(N^{-3a})
  = O(N^{-3a}).
\]
\end{proof}

\begin{rem} \label{r:gj}
The constants in \eqref{gj} are essentially forced. More generally, we consider
\[
  g_j = I_j\bigg\{c_0+c_1\sum_{i\neq j}\Big(I_i^2-\frac12\Big)+c_2\big(I_0-d\big)\bigg\},
  \qquad c_0,c_1,c_2 \in \R.
\]
The proof of Lemma~\ref{l:flux}\ref{i:flux:exp} gives
\[
  \Phi_j = \frac{c_0}2\lambda_j+\frac{c_2(d-1)}4\lambda_0\lambda_j
           -\frac{c_0}{24}\lambda_j^3+\frac{c_1}{16}\lambda_j\sum_{i\neq j}\lambda_i^2
           +O\big(\lambda_0^2|\lambda|+|\lambda_0||\lambda|^3+|\lambda|^5\big),
\]
and thus, at $\blam=\blam^N$,
\[
  F_{ij} = c_0\delta_{ij}
  +N^{-2a}\Big\{c_1u_iu_j+\delta_{ij}\Big[\frac{c_2(d-1)}2\,\pi+\frac{c_1}2|u|^2-\Big(c_0+\frac32c_1\Big)u_j^2\Big]\Big\}
  +O(N^{-4a}).
\]
The convection term $\sum_j\partial_j(u_iu_j)$ appears with coefficient one if and only if $c_1=1$. The anisotropic term $\delta_{ij}u_j^2$, whose divergence $\partial_i(u_i^2)$ is not of Navier--Stokes form, vanishes if and only if $c_0 = -\frac32c_1 = -\frac32$. The pressure enters only through $\lambda_0^N$, and therefore requires $c_2 \neq 0$. The value $c_2 = \frac2{d-1}$ is a normalization: it yields $\lambda_0^N = N^{-2a}\pi$ with $\pi = p-\frac12|u|^2$ in \eqref{blamN}. Any other $c_2 \neq 0$ can be compensated by replacing $\pi$ with $\frac{2}{(d-1)c_2}\pi$ in \eqref{blamN}. Finally, $F_{0j} = c_2(d-1)N^{-a} u_j+O(N^{-3a})$ has zero divergence at leading order for every $c_2$.

The drift of a single occupation vector can be counterintuitive. By \eqref{gb}, an occupation vector $\xi$ has a drift in direction $e_j$ with mean velocity proportional to $g_j(\xi)-\Phi_j$. Already at the half-filled state, $E_{\mu_\bzero}[g_1 \,|\, I_1 = 1] = -\frac32$, so an occupation vector conditioned on $I_1=1$ has on average a drift toward $-e_1$. This produces the constant momentum flux $F_{ij}(\bzero) = -\frac32\delta_{ij}$, which has zero divergence. The value $c_0=-\frac32$ is fixed by requiring the quadratic part of the flux to be isotropic. The macroscopic flux is determined by the $\blam$-dependent terms, which have the expected signs; for instance, the mass flux $F_{0j}(\blam^N) = 2N^{-a}u_j+O(N^{-3a})$ points in the direction of the momentum.
\end{rem}

\section{Proof of Theorem \ref{t}}
\label{s:ent:prod}

We use Yau's entropy inequality \cite{Yau} (see also \cite[p.~120 and p.~342]{KL}),
\begin{equation} \label{Yau} 
  H(\mu_t^N | \nu_t^N)
  \leq H(\mu^N | \nu_0^N) + \E_{\mu^N} \bigg[ \int_0^t \big(L_N^*\bone-\partial_s \log\nu_s^N\big)\big(\eta^N(s)\big) \, ds \bigg],
\end{equation}
where, for each $s$, $L_N^*$ denotes the adjoint of $L_N$ in $L^2(\nu_s^N)$. After introducing some notation, we compute $L_N^*\bone$ and $\partial_t\log\nu_t^N$ in Section~\ref{s:ent:prod:adj}. We expand the antisymmetric part of $L_N^*\bone$ in Section~\ref{s:ent:prod:a} and its symmetric part in Section~\ref{s:ent:prod:s}, and we combine all terms in Section~\ref{s:ent:prod:end}. The entropy inequality and the final law-of-large-numbers argument are the same as in \cite{vMTX}. In Sections~\ref{s:ent:prod:a}--\ref{s:ent:prod:s} we use the Boltzmann--Gibbs principle, Proposition~\ref{p:BG}, which we state and prove in Section~\ref{s:BG}.

We fix $t \in [0,T]$ and write
\[
  \blam_x=\blam^N\Big(t,\frac xN\Big), \qquad
  \bq_x=\bQ(\blam_x).
\]
We recall the bonds $b=(x,y)$ and the differences $\bI_b$, $\eta_b(v)$ and $g_b$ from \eqref{bond:diff} and \eqref{gb}. For a bond $b=(x,y)$, we put
\begin{equation*}
  \blam_b := \blam_x-\blam_y.
\end{equation*}
Since $\blam^N$ in \eqref{blamN} satisfies \eqref{BG:profile} below,
\begin{equation} \label{bond:size}
  |\blam_b|+|\blam_b\cdot\bI_b(\eta)| \leq CN^{-1-a}.
\end{equation}
We first note from \eqref{mulam} that 
\begin{equation} \label{pfzu}
  \log\nu_t^N(\eta) = \sum_x \big[\blam_x\cdot\bI(\eta_x)-\log Z(\blam_x)\big].
\end{equation}
A site exchange across $b$ changes only the terms at $x$ and $y$. Hence
\begin{equation} \label{ratio:s}
  \log\frac{\nu_t^N(\eta^b)}{\nu_t^N(\eta)}
  = \blam_x\cdot\bI(\eta_y)+\blam_y\cdot\bI(\eta_x)-\blam_x\cdot\bI(\eta_x)-\blam_y\cdot\bI(\eta_y)
  = -\blam_b\cdot\bI_b(\eta).
\end{equation}
Similarly, by the product form \eqref{mulam:prod}, an exchange of species $v$ across $b$ changes only the factors of $(x,v)$ and $(y,v)$. Hence
\begin{equation} \label{ratio:v}
  \log\frac{\nu_t^N(\eta^{b,v})}{\nu_t^N(\eta)}
  = (\blam_x\cdot\bv)\big(\eta_y(v)-\eta_x(v)\big)+(\blam_y\cdot\bv)\big(\eta_x(v)-\eta_y(v)\big)
  = -(\blam_b\cdot\bv)\,\eta_b(v).
\end{equation}

\subsection{Computation of $L_N^*\bone$ and $\partial_t\log\nu_t^N$}
\label{s:ent:prod:adj}

All summands in \eqref{LNv}, \eqref{LNss} and \eqref{LNsa} have the form $(Af)(\eta) := c(\eta)[f(\sigma\eta)-f(\eta)]$, where $\sigma$ is an involution of $X_N$ and $c : X_N \to \R$. Throughout this subsection, $A^*$ denotes the adjoint of an operator $A$ in $L^2(\nu_t^N)$. The change of variables $\eta \mapsto \sigma\eta$ gives
\[
  \langle \bone, Af\rangle_{\nu_t^N}
  = \sum_\eta \nu_t^N(\sigma\eta)c(\sigma\eta)f(\eta) - \sum_\eta \nu_t^N(\eta)c(\eta)f(\eta),
\]
and thus
\begin{equation*}
  (A^*\bone)(\eta) = c(\sigma\eta)\frac{\nu_t^N(\sigma\eta)}{\nu_t^N(\eta)}-c(\eta).
\end{equation*}
For $L_N^{\mathsf v}$ and $L_N^{\mathsf s,s}$ we have $c=1$, and \eqref{ratio:s}--\eqref{ratio:v} give 
\[
  (L_N^{\mathsf v})^*\bone = \sum_b\sum_v\big(e^{-(\blam_b\cdot\bv)\eta_b(v)}-1\big), \qquad
  (L_N^{\mathsf s,s})^*\bone = \sum_b\big(e^{-\blam_b\cdot\bI_b}-1\big).
\]
For $L_N^{\mathsf s,a}$ we have $c = 2N^{a-1}g_b$ and $g_b(\eta^b) = -g_b(\eta)$. Hence, using $\sum_b g_b(\eta)=0$,
\[
  (L_N^{\mathsf s,a})^*\bone
  = -2N^{a-1}\sum_b g_b\big(e^{-\blam_b\cdot\bI_b}+1\big)
  = -2N^{a-1}\sum_b g_b\big(e^{-\blam_b\cdot\bI_b}-1\big).
\]
Finally, $(L_N^{\mathsf c})^*\bone = 0$. Indeed, fix $x$ and, for $\omega=(v,w,v',w') \in \cC$, put $\omega' := (v',w',v,w) \in \cC$. If $p(x,\omega,\eta)=1$, then $p(x,\omega',\eta^{x,\omega}) = 1$ and $(\eta^{x,\omega})^{x,\omega'} = \eta$. Hence $(\omega,\eta) \mapsto (\omega',\eta^{x,\omega})$ is a bijection of $\{(\omega,\eta) : p(x,\omega,\eta)=1\}$ onto itself. Moreover, $\nu_t^N(\eta^{x,\omega}) = \nu_t^N(\eta)$ for such pairs by \eqref{pfzu}, because collisions preserve $\bI(\eta_x)$ (Lemma~\ref{l:invmeas}\ref{i:diff:c}). Therefore,
\[
  \sum_\eta\sum_{\omega \in \cC}\nu_t^N(\eta)p(x,\omega,\eta)f(\eta^{x,\omega})
  = \sum_\eta\sum_{\omega \in \cC}\nu_t^N(\eta)p(x,\omega,\eta)f(\eta),
\]
i.e., $\langle\bone,L_N^{\mathsf c}f\rangle_{\nu_t^N} = 0$ for all $f$. Collecting these terms with the prefactors in \eqref{LN}, we obtain
\begin{align} \notag
  \big(\tfrac12 N^2L_N^{\mathsf s,a}\big)^*\bone 
  &= -N^{1+a} \sum_b g_b \big(e^{-\blam_b\cdot\bI_b}-1\big), \\
  \big[N^2\big(\tfrac12 L_N^{\mathsf v}+L_N^{\mathsf c}+\tfrac12 L_N^{\mathsf s,s}\big)\big]^*\bone 
  &= \frac{N^2}{2}\sum_b
     \bigg\{e^{-\blam_b\cdot\bI_b}-1+\sum_v\big(e^{-(\blam_b\cdot\bv)\eta_b(v)}-1\big)\bigg\}.
  \label{adj:s}
\end{align}

For the time derivative, we use $\nabla_\blam\log Z = \bQ$, which follows from \eqref{pfzv} and \eqref{bQ}. Hence, recalling \eqref{pfzu},
\begin{equation} \label{dt:log}
  \partial_t\log\nu_t^N(\eta)
  = \sum_x \partial_t\blam_x\cdot\big(\bI(\eta_x)-\nabla_\blam\log Z(\blam_x)\big)
  = \sum_x \partial_t\blam_x\cdot\big(\bI(\eta_x)-\bq_x\big).
\end{equation}

\subsection{The antisymmetric contribution to \eqref{Yau}}
\label{s:ent:prod:a}

Since $e^w-1 = w+O(w^2)$, \eqref{bond:size} and $|g_b| \leq C$ give
\begin{align*}
  \big(\tfrac12 N^2L_N^{\mathsf s,a}\big)^*\bone (\eta)
  &= N^{1+a}\sum_b g_b(\eta)\,\blam_b\cdot\bI_b(\eta) + O(N^{d-1-a}) \\
  &= N^{1+a} \sum_b \blam_b\cdot\bJ_j(\eta_x,\eta_y) + O(N^{d-1-a}),
\end{align*}
where we used $g_b\bI_b = \bJ_j(\eta_x,\eta_y)$ in the second step. By \eqref{bond:size}, the coefficients $N^{1+a}\blam_b$ are uniformly bounded. Hence we may apply Proposition~\ref{p:BG} to $h(\eta) := J_{\alpha j}(\eta_0,\eta_{e_j})$ for each $\alpha, j$. Since $\tilde h(\bq) = F_{\alpha j}(\bLam(\bq))$ by \eqref{F:Phi}, this replaces the currents $\bJ_j(\eta_x,\eta_y)$ by
\begin{equation*}
  \bF_j(\blam_x)+\nabla_\bq ( \bF_j \circ \bLam)(\bq_x) \, \big(\bI(\eta_x)-\bq_x\big).
\end{equation*}

\emph{The constant term.} By \eqref{F:Phi}, $\bF_j = 2\nabla_\blam\Phi_j$. A Taylor expansion of $\Phi_j(\blam_y) = \Phi_j(\blam_x-\blam_b)$ around $\blam_x$ therefore gives
\begin{equation*}
  \blam_b\cdot\bF_j(\blam_x)
  = 2\big[\Phi_j(\blam_x)-\Phi_j(\blam_y)\big]+O(|\blam_b|^2).
\end{equation*}
The term in brackets cancels out when summed over $x$. After multiplication by $N^{1+a}$, the total error is $O(N^{1+a}N^dN^{-2-2a}) = O(N^{d-1-a})$.

\emph{The linear term.} Using $\nabla_\bq\bLam(\bq_x) = (\nabla_\blam\bQ(\blam_x))^{-1}$ and that $\nabla_\blam\bF_j$ and $\nabla_\blam\bQ$ are symmetric (see Lemma~\ref{l:flux}\ref{i:flux:F} and \eqref{dlam}), we get
\begin{equation*}
  \nabla_\bq ( \bF_j \circ \bLam)(\bq_x)^\top
  = (\nabla_\blam\bQ(\blam_x))^{-1}\nabla_\blam\bF_j(\blam_x).
\end{equation*}
Hence the linear term equals $N^{1+a}\sum_x\sum_j \big[(\nabla_\blam\bQ(\blam_x))^{-1}\nabla_\blam\bF_j(\blam_x)\blam_b\big]\cdot\big(\bI(\eta_x)-\bq_x\big)$. A Taylor expansion gives $\blam_b=-N^{-1}\partial_j\blam^N(t,N^{-1}x)+O(N^{-2-a})$, and the chain rule gives $\nabla_\blam\bF_j(\blam^N)\partial_j\blam^N = \partial_j\big[\bF_j(\blam^N)\big]$. Thus the coefficient of $\bI(\eta_x)-\bq_x$ is
\begin{equation} \label{a:lin}
  -N^{a}(\nabla_\blam\bQ(\blam_x))^{-1}
     \sum_{j=1}^d\partial_j \big[\bF_j(\blam^N) \big] \Big(t,\frac xN\Big)
     +O(N^{-1}).
\end{equation}

\subsection{The symmetric contribution to \eqref{Yau}}
\label{s:ent:prod:s}

We expand both exponentials in \eqref{adj:s} as $e^w-1 = w+\frac12 w^2+O(|w|^3)$. By \eqref{bond:diff}, $\sum_v (\blam_b\cdot\bv)\eta_b(v) = \blam_b\cdot\bI_b$, $(\blam_b\cdot\bI_b)^2 = \blam_b\cdot(\bI_b\otimes\bI_b)\blam_b$ and $(\blam_b\cdot\bv)^2\eta_b(v)^2 = \blam_b\cdot(\bv\otimes\bv)\blam_b\,\eta_b(v)^2$. Together with \eqref{bond:size} and \eqref{adj:s}, this gives
\[
  \big[N^2\big(\tfrac12 L_N^{\mathsf v}+L_N^{\mathsf c}+\tfrac12 L_N^{\mathsf s,s}\big)\big]^*\bone (\eta)
  = -N^2\sum_b\blam_b\cdot\bI_b(\eta)
     +\frac{N^2}{4}\sum_b\blam_b\cdot \Xi_b(\eta)\blam_b
     +O(N^{d-1-3a}),
\]
where 
\begin{equation*}
  \Xi_b(\eta) := \bI_b(\eta)\otimes\bI_b(\eta)+\sum_v\bv\otimes\bv\,\eta_b(v)^2.
\end{equation*}
For the first term, summation by parts in each direction $j$ yields
\[
  \sum_x(\blam_x-\blam_{x+e_j})\cdot\big(\bI(\eta_x)-\bI(\eta_{x+e_j})\big)
  = -\sum_x(\blam_{x+e_j}+\blam_{x-e_j}-2\blam_x)\cdot\bI(\eta_x).
\]
Summing over $j$ and recalling \eqref{DeltaN}, we arrive at
\begin{equation} \label{s:exp}
  \big[N^2\big(\tfrac12 L_N^{\mathsf v}+L_N^{\mathsf c}+\tfrac12 L_N^{\mathsf s,s}\big)\big]^*\bone (\eta)
  = \sum_x\Delta_N\blam_x\cdot\bI(\eta_x)
     +\frac{N^2}{4}\sum_b\blam_b\cdot \Xi_b(\eta)\blam_b
     +O(N^{d-1-3a}).
\end{equation}

\emph{The quadratic term.} Under $\mu_\blam\otimes\mu_\blam$, the first term in $\Xi_b$ has mean $2\operatorname{Cov}_{\mu_\blam}(\bI) = 2\nabla_\blam\bQ(\blam)$ by \eqref{dlam}. For the second term, $E[\eta_b(v)^2] = 2 \theta(\blam\cdot\bv) [1-\theta(\blam\cdot\bv)] = 2 \theta'(\blam\cdot\bv)$. Hence its mean is $2\sum_v\bv\otimes\bv\,\theta'(\blam\cdot\bv) = 2\nabla_\blam\bQ(\blam)$ by \eqref{bQ}. Therefore, in view of Proposition~\ref{p:BG},
\begin{equation*}
  \tilde\Xi(\bq)=4\nabla_\blam\bQ(\bLam(\bq)).
\end{equation*}
We apply Proposition~\ref{p:BG} to each entry of $\Xi_b$, with the coefficients $\frac14 N^2\lambda_{b,\alpha}\lambda_{b,\beta}=O(N^{-2a})$. This replaces the quadratic term by
\[
  N^2\sum_b\blam_b\cdot\nabla_\blam\bQ(\blam_x)\blam_b
  + N^2 \sum_b\blam_b\cdot\Big[\nabla_\bq (\nabla_\blam\bQ \circ \bLam) (\bq_x)\big(\bI(\eta_x)-\bq_x\big)\Big]\blam_b.
\]
By Lemma~\ref{l:flux}\ref{i:flux:Q} and \eqref{BG:profile}, $\nabla_\bq (\nabla_\blam\bQ \circ \bLam) (\bq_x) = \nabla_\blam^2\bQ(\blam_x)\nabla_\bq\bLam(\bq_x) = O(N^{-a})$. Hence, by \eqref{bond:size}, the second term is $O(N^{d-3a})$.

\emph{The linear term.} We split $\bI(\eta_x) = \bq_x+\big(\bI(\eta_x)-\bq_x\big)$ in the first term of \eqref{s:exp}. The constant part cancels with the first term in the previous display, because, by summation by parts as above and a Taylor expansion of $\bQ$,
\begin{align} \notag
  \sum_x\Delta_N\blam_x\cdot\bq_x
  &= -N^2\sum_b\blam_b\cdot(\bq_x-\bq_y) \\
  &= -N^2\sum_b\blam_b\cdot\nabla_\blam\bQ(\blam_x)\blam_b
     +O(N^{d-1-3a}). \notag
\end{align}
The remaining linear term has coefficient $\Delta_N\blam_x$; we write it in terms of $\Delta \bq^N$. Since $\bq^N = \bQ(\blam^N)$, the chain rule gives
\[
  \Delta\bq^N = \nabla_\blam\bQ(\blam^N)\Delta\blam^N + \sum_{j=1}^d\nabla_\blam^2\bQ(\blam^N)[\partial_j\blam^N,\partial_j\blam^N],
  \qquad
  \partial_t\bq^N = \nabla_\blam\bQ(\blam^N)\partial_t\blam^N.
\]
By Lemma~\ref{l:flux}\ref{i:flux:Q}, $\nabla_\blam^2\bQ(\blam^N) = O(N^{-a})$, so the sum over $j$ is $O(N^{-3a})$. Moreover, $\Delta_N\blam_x = \Delta\blam^N(t,N^{-1}x)+O(N^{-1-a})$ by the $C^3$ bound on $\blam^N$. Hence
\begin{align} \label{s:lin}
  \Delta_N\blam_x
  &= (\nabla_\blam\bQ(\blam_x))^{-1}\Delta\bq^N\Big(t,\frac xN\Big)
      +O(N^{-3a}+N^{-1-a}), \\
  \partial_t\blam_x
  &= (\nabla_\blam\bQ(\blam_x))^{-1}\partial_t\bq^N\Big(t,\frac xN\Big). \notag
\end{align}

\subsection{Conclusion of the proof}
\label{s:ent:prod:end}

Let $H_N(t):=H(\mu_t^N | \nu_t^N)$. We apply the expansions in Sections~\ref{s:ent:prod:a}--\ref{s:ent:prod:s} to \eqref{Yau}. By \eqref{a:lin}, \eqref{s:lin}, \eqref{dt:log} and the symmetry of $\nabla_\blam\bQ$, the terms which are linear in $\bI(\eta_x)-\bq_x$ add up to
\[
  -\sum_x \big(\bI(\eta_x)-\bq_x\big)\cdot(\nabla_\blam\bQ(\blam_x))^{-1}\Big[\partial_t\bq^N-\Delta\bq^N+N^a\sum_{j=1}^d\partial_j\bF_j(\blam^N)\Big]\Big(t,\frac xN\Big),
\]
up to the errors collected above. The term in square brackets is the residual $\bR^N$ in \eqref{R}, including its mass component. The applications of Proposition~\ref{p:BG} contribute $C\int_0^tH_N(s)\,ds + CN^{d-2a-\e_0}$, and all other errors are bounded by $C[N^{d-3a}+N^{d-1}]$. This gives
\begin{align} \notag
  H_N(t)
  &\leq H_N(0)+C\int_0^t H_N(s)\,ds \\
  &\quad -\int_0^t\sum_x E_{\mu_s^N}\big[\bI(\eta_x)-\bq_x\big]\cdot
                (\nabla_\blam\bQ(\blam_x))^{-1}\bR^N\Big(s,\frac xN\Big)\,ds \notag \\
  &\quad +C\big[N^{d-2a-\e_0}+N^{d-3a}+N^{d-1}\big].
  \label{H:prod}
\end{align}

To the integrand of the second time integral, we apply the entropy inequality $E_{\mu}[X] \leq H(\mu|\nu)+\log E_\nu[e^X]$ to $\pm X$ with 
\[
  X := \sum_x\bc_x\cdot(\bI(\eta_x)-\bq_x), \qquad
  \bc_x := (\nabla_\blam\bQ(\blam_x))^{-1}\bR^N \Big( s, \frac xN \Big),
\]
$\mu = \mu_s^N$ and $\nu = \nu_s^N$. 
For the exponential term, since $\bc_x$ is deterministic with $|\bc_x| \leq 1$, the independence, boundedness and centering of $\bI(\eta_x)-\bq_x$ under $\nu_s^N$ give
\[
  \log E_{\nu_s^N}\left[\exp\Big(\sum_x\bc_x\cdot\big(\bI(\eta_x)-\bq_x\big)\Big)\right]
  \leq C\sum_x|\bc_x|^2.
\]
Since $|\bc_x| \leq CN^{-2a}$ by \eqref{R:bound}, this gives
\begin{equation*}
  \left|\sum_x E_{\mu_s^N}\big[\bI(\eta_x)-\bq_x\big]\cdot
                  (\nabla_\blam\bQ(\blam_x))^{-1}\bR^N\Big(s,\frac xN\Big)\right|
  \leq H_N(s)+CN^{d-4a}.
\end{equation*}

In conclusion, with
\begin{equation} \label{delta}
  \delta := \min\{\e_0,a,1-2a\}>0,
\end{equation}
\eqref{H:prod} becomes
\begin{equation*}
  H_N(t) \leq H_N(0)+C\int_0^t H_N(s)\,ds+CN^{d-2a-\delta}.
\end{equation*}
Gronwall's inequality proves \eqref{Ht:bound} and \eqref{Ht}. Finally, the exponential-moment argument in \cite[Corollary 2.8]{vMTX} applies to the centered momentum under $\nu_t^N$. Since
\[
  N^a(q_{1,x},\ldots,q_{d,x})
  = u\Big(t,\frac xN\Big)+O(N^{-2a})
\]
by \eqref{F:exp}, it gives \eqref{LLN}. This completes the proof of Theorem \ref{t}.

\section{The Boltzmann--Gibbs principle}
\label{s:BG}

We recall that $\nu_{\bq_*}^N=\mu_\bzero^N$. Let $\blam^N : [0,T] \times \T^d \to \R^{d+1}$ be a deterministic profile such that
\begin{equation} \label{BG:profile}
  \sup_{[0,T] \times \T^d}\big(|\blam^N|+|\nabla\blam^N|\big) \leq CN^{-a},
  \qquad
  \nu_t^N (\eta) := \mu_{\blam^N(t,\cdot)}^N (\eta) := \prod_{x \in \T_N^d} \mu_{\blam^N(t,N^{-1}x)} (\eta_x).
\end{equation}
For $(t,x) \in [0,T] \times \T_N^d$ and a local function $h : (\{0,1\}^\cV)^{\Z^d} \to \R$, we set $\bq_{t,x}:=\bQ(\blam^N(t,N^{-1}x))$ and, for $N$ large enough such that $h$ can be interpreted as a function $X_N \to \R$, let the remainder $f_{t,x} : X_N \to \R$ be given by
\begin{equation*}
  f_{t,x}(\eta)
  := \tau_xh (\eta) -\tilde h(\bq_{t,x})
       -\nabla_\bq\tilde h(\bq_{t,x})\cdot\big(\bI(\eta_x)-\bq_{t,x}\big),
  \qquad
  \tilde h(\bq):=E_{\nu_\bq^N}[h].
\end{equation*}

\begin{prop}[Boltzmann--Gibbs principle] \label{p:BG}
Let $a > 0$ satisfy the upper bound in \eqref{a}. If $H(\mu^N | \nu_0^N) \leq C_0N^{d-2a}$, then for any deterministic coefficients $c_{t,x}^N$, measurable in $(t,x) \in [0,T] \times \T_N^d$ for all $N$, and uniformly bounded in $t,x,N$,
\begin{equation} \label{BG:bound}
  \E_{\mu^N}\Bigg[\Bigg|\int_0^t\sum_{x \in \T_N^d}
       c_{s,x}^N f_{s,x}(\eta^N(s))\,ds \Bigg|\Bigg] 
  \leq C\int_0^t H(\mu_s^N | \nu_s^N)\,ds
       +CN^{d-2a-\e_0},
\end{equation}
where $\e_0 = \e_0(d,a) > 0$ is the deterministic constant in \eqref{eps0}.
\end{prop}

The bound \eqref{BG:bound} is the same as in its counterpart \cite[Theorem 4.1]{vMTX}.
The differences are in the setting; we use a different generator $L_N$ (recall Section \ref{s:setting}) and we consider a larger class of profiles $\blam^N$.

\begin{proof}
We follow the proof of \cite[Theorem 4.1]{vMTX} and focus on the adjustments needed for the different generator $L_N$. Regarding the more general profile $\blam^N$, we note that the proof in \cite{vMTX} uses $\blam^N$ only through the following three properties: the bound
\begin{equation} \label{BG:K}
  \begin{aligned}
  \log E_{\nu_{\bq_*}^N}\left[\left(\frac{d\nu_0^N}{d\nu_{\bq_*}^N}\right)^2\right]
  &= \sum_{x \in \T_N^d}\Big[\log Z\big(2\blam^N(0,N^{-1}x)\big)-2\log Z\big(\blam^N(0,N^{-1}x)\big)+\log Z(\bzero)\Big] \\
  &= O(N^{d-2a})
  \end{aligned}
\end{equation}
in \cite[(4.7)]{vMTX}, the proximity of $\bq_{t,x}$ to $\bq_*$, and the bound $|\bq_{t,y}-\bq_{t,x}| \leq CN^{-1-a}|y-x|$. All three follow from \eqref{BG:profile}; in particular, no evolution equation for the profile is used. Hence, below we only need to deal with the different generator.

As in \cite[(4.2)]{vMTX}, we take $M = M(N) \ll N$, to be specified later, and split
\[
  f_{t,x} = m_{t,x} + E_{\nu_{\bq_*}^N}\big[f_{t,x} \,\big|\, \bI_x^M\big],
  \qquad
  \bI_x^M (\eta) := \frac1{|\Lambda_M|}\sum_{y \in \Lambda_{x,M}}\bI(\eta_y),
\]
where $\Lambda_{x,M} := \{y \in \T_N^d : y-x \in \Lambda_M\}$. This formula defines $m_{t,x}$. The contribution of $m_{t,x}$ to the left-hand side of \eqref{BG:bound} is estimated in \cite[Lemma 4.2]{vMTX} by $CM^{\frac12(\kappa+d)}N^{d-1-a}$, and the contribution of the conditional expectation is estimated in \cite[Lemma 4.3]{vMTX} by $C\int_0^t H(\mu_s^N|\nu_s^N)\,ds + C\big(N^{2a}M^{-d}+M^2N^{-2}\big)N^{d-2a}$. Below, we show that both estimates also hold for our $L_N$. Then, as shown in \cite{vMTX}, Proposition \ref{p:BG} follows from these two estimates by basic computations. These computations result in the choice $M=\lfloor N^\sigma\rfloor$ with $\sigma := \frac{\kappa a+d}{d(\kappa+d)}$ and 
\begin{equation} \label{eps0}
  \e_0 := \min\Big\{1-a-\frac12 \sigma(\kappa+d),\ \sigma d-2a,\ 2-2\sigma\Big\} > 0.
\end{equation}
\smallskip

\emph{The term with $m_{t,x}$.} As in the proof of \cite[Lemma 4.2]{vMTX}, we apply the entropy inequality with respect to the law $\P_{\nu_{\bq_*}^N}$ of the process started from $\nu_{\bq_*}^N = \mu_\bzero^N$. This process is stationary, because $\mu_\bzero^N$ is invariant under $L_N$ by Lemma~\ref{l:invmeas}\ref{i:inv}. For every $\gamma > 0$, this yields \cite[(4.5)]{vMTX}, i.e.,
\begin{multline*}
  \E_{\mu^N}\Bigg[\Bigg|\int_0^t\sum_{x \in \T_N^d} c_{s,x}^N m_{s,x}(\eta^N(s))\,ds \Bigg|\Bigg] \\
  \leq \frac1\gamma H\big(\P_{\mu^N} \big| \P_{\nu_{\bq_*}^N}\big)
  + \frac1\gamma \log \E_{\nu_{\bq_*}^N}\Bigg[\exp\Bigg(\gamma\Bigg|\int_0^t\sum_{x \in \T_N^d} c_{s,x}^N m_{s,x}(\eta^N(s))\,ds \Bigg|\Bigg)\Bigg].
\end{multline*}
The bound $H(\P_{\mu^N} | \P_{\nu_{\bq_*}^N}) = H(\mu^N | \nu_{\bq_*}^N) = O(N^{d-2a})$ on the entropy term in \cite[(4.6)--(4.7)]{vMTX} does not depend on $L_N$; it uses only \eqref{BG:K}. To bound the exponential term, we use $e^{|z|} \leq e^z+e^{-z}$ and the Feynman--Kac formula \cite[Appendix 1, Lemma 7.2]{KL}, which applies because $\nu_{\bq_*}^N$ is invariant under $L_N$. As in \cite{vMTX}, this shows that it is sufficient to prove that, for $1 \ll \gamma \ll N^2M^{-\kappa-d}$,
\begin{equation} \label{BG:FK}
  \frac1\gamma\int_0^t \sup_g\bigg\{\gamma\sum_{x \in \T_N^d}\big\langle c_{s,x}^N m_{s,x}, g\big\rangle_{\nu_{\bq_*}^N} - \big\langle \sqrt g,-L_N\sqrt g\big\rangle_{\nu_{\bq_*}^N}\bigg\}\,ds
  \leq C\gamma M^{\kappa+d}N^{d-2},
\end{equation}
where the supremum is taken over all probability densities $g$ with respect to $\nu_{\bq_*}^N$. Indeed, the choice $\gamma = M^{-\frac12(\kappa+d)}N^{1-a}$ then yields the bound $CM^{\frac12(\kappa+d)}N^{d-1-a}$ stated above. The left-hand side of \eqref{BG:FK} is \cite[(4.8)]{vMTX}, and the generator enters only through the Dirichlet form with $\psi := \sqrt g$. For the present generator, Lemma~\ref{l:invmeas}\ref{i:adj:sa} and the decomposition in the proof of the second inequality in \eqref{sg}, now on the torus, give 
\begin{align} \notag
  \langle \psi,-L_N\psi\rangle_{\nu_{\bq_*}^N}
  &= N^2\big\langle \psi,-\big(\tfrac12 L_N^{\mathsf v}+L_N^{\mathsf c}+\tfrac12 L_N^{\mathsf s,s}\big)\psi
                         \big\rangle_{\nu_{\bq_*}^N} \\
  &\geq \frac{N^2}{2}
       \big\langle \psi,-(L_N^{\mathsf v}+L_N^{\mathsf c})\psi\big\rangle_{\nu_{\bq_*}^N} \notag \\
  &\geq \frac{N^2}{2|\Lambda_M|}\sum_{x \in \T_N^d}
       \big\langle \psi,-(L_{\Lambda_{x,M}}^{\mathsf v}+L_{\Lambda_{x,M}}^{\mathsf c})\psi
                       \big\rangle_{\nu_{\bq_*}^N}.
  \label{BG:loc}
\end{align}
Here the restricted generators $L_{\Lambda_{x,M}}^{\mathsf v}$, $L_{\Lambda_{x,M}}^{\mathsf c}$ are defined as in \eqref{LMv}--\eqref{LMc} with $\Lambda_M$ replaced by $\Lambda_{x,M}$; they contain only transitions inside that box. The last inequality in \eqref{BG:loc} holds because every bond is contained in at most $|\Lambda_M|$ boxes $\Lambda_{x,M}$. Up to the factor $\frac12$, the right-hand side of \eqref{BG:loc} is the localized Dirichlet form obtained in \cite[Section 4]{vMTX}. Therefore, the remainder of the proof of \cite[Lemma 4.2]{vMTX}, i.e., the conditioning on the boxes, the decomposition into microcanonical measures and the Rayleigh estimate based on the spectral gap in \eqref{sg}, applies verbatim; see \cite[(4.9)--(4.12)]{vMTX}. The factor $\frac12$ changes only the constants.
\smallskip

As in the proof of \cite[Lemma 4.3]{vMTX}, we apply the entropy inequality with respect to $\nu_t^N$, separate the event on which $\bI_x^M$ is far from the local average of $\bq_{t,y}$, $y \in \Lambda_{x,M}$, and estimate the conditional expectation on the complementary event by a Taylor expansion combined with the equivalence of ensembles. This proof does not involve the generator $L_N$, and it uses the profile only through \eqref{BG:profile}, as noted at the start of the proof. Hence it applies verbatim.
\end{proof}

\section*{Acknowledgments}

PvM and KT were supported by JSPS KAKENHI Grant Numbers JP24K06843 and JP26K06832, respectively.
LX was supported by the project Dipartimento di Eccellenza of MUR, Italy, and the Italian Ministry of Foreign Affairs and International Cooperation Grant Number BR26GR05.

\section*{Use of generative AI}

We have used generative AI as a tool for constructing proofs and preparing the manuscript. However, the authors have assessed every statement and take full responsibility for them.


\begin{thebibliography}{99}

\bibitem{BL}{\sc J.\ Beltr\'an and C.\ Landim},
{\it A lattice gas model for the incompressible Navier--Stokes equation}.
Ann. Inst. H. Poincar\'e Probab. Statist., {\bf 44} (2008), no.\ 5, 886--914.

\bibitem{Brown}{\sc L.\,D.\ Brown},
{\it Fundamentals of Statistical Exponential Families with Applications in Statistical Decision Theory}.
IMS Lecture Notes Monogr. Ser., {\bf 9}, Institute of Mathematical Statistics, Hayward, CA, 1986.

\bibitem{EMY}{\sc R.\ Esposito, R.\ Marra and H.-T.\ Yau},
{\it Navier--Stokes equations for stochastic particle systems on the lattice}.
Commun. Math. Phys., {\bf 182} (1996), 395--455.

\bibitem{KL}{\sc C.\ Kipnis and C.\ Landim},
{\it Scaling Limits of Interacting Particle Systems}.
Grundlehren Math. Wiss., {\bf 320}, Springer, Berlin, 1999.

\bibitem{MB}{\sc A.\,J.\ Majda and A.\,L.\ Bertozzi},
{\it Vorticity and Incompressible Flow}.
Cambridge Texts Appl. Math., {\bf 27}, Cambridge University Press, Cambridge, 2002.

\bibitem{QY}{\sc J.\ Quastel and H.-T.\ Yau},
{\it Lattice gases, large deviations, and the incompressible Navier--Stokes equations}.
Ann. of Math. (2), {\bf 148} (1998), 51--108.

\bibitem{Yau}{\sc H.-T.\ Yau},
{\it Relative entropy and hydrodynamics of Ginzburg--Landau models}.
Lett. Math. Phys., {\bf 22} (1991), 63--80.

\bibitem{vMTX}{\sc P.\ van Meurs, K.\ Tsunoda and L.\ Xu},
{\it Incompressible limit for weakly asymmetric simple exclusion processes coupled through collision}.
Electron. J. Probab., {\bf 29} (2024), Paper No.\ 162, 1--36.

\bibitem{SWK2017}{\sc G.\ M.\ Sch\"utz and B.\ Wehefritz--Kaufmann},
{\it Kardar--Parisi--Zhang modes in $d$-dimensional directed polymers}.
Phys. Rev. E, {\bf 96} (2017), 032119.

\end{thebibliography}
\end{document}